\documentclass[12pt,oneside]{amsart}
\usepackage[T1]{fontenc}
\usepackage[utf8]{inputenc}
\usepackage{libertinus}
\usepackage[margin=1in]{geometry}
\usepackage{amsmath,amssymb,amsthm}
\usepackage{mathrsfs}
\usepackage{graphicx}
\usepackage{tikz-cd}
\usepackage{enumitem}
\usepackage{microtype}
\usepackage{xurl}
\usepackage{xcolor}
\definecolor{urlblue}{rgb}{0,0,0.65}
\usepackage[
  colorlinks=true,
  linkcolor=urlblue,
  citecolor=urlblue,
  urlcolor=urlblue
]{hyperref}
\allowdisplaybreaks
\numberwithin{equation}{section}
\newtheorem{theorem}{Theorem}[section]
\newtheorem{proposition}[theorem]{Proposition}
\newtheorem{lemma}[theorem]{Lemma}
\newtheorem{corollary}[theorem]{Corollary}
\theoremstyle{definition}\newtheorem{definition}[theorem]{Definition}

\theoremstyle{remark}\newtheorem{remark}[theorem]{Remark}
\newcommand{\C}{\mathbb C}
\newcommand{\PP}{\mathbb P}
\newcommand{\Gm}{\mathbb G_m}
\newcommand{\cO}{\mathcal O}
\DeclareMathOperator{\pos}{pos}
\DeclareMathOperator{\Lie}{Lie}
\DeclareMathOperator{\Hom}{Hom}
\DeclareMathOperator{\Ad}{Ad}
\DeclareMathOperator{\Aut}{Aut}

\title[Global existence of difference opers]
{Global existence of difference oper structures\\
for reductive groups}
\author{Rudrendra Kashyap}
\address{Department of Mathematics, University of Pittsburgh, Pittsburgh, Pennsylvania, USA}
\email{ruk26@pitt.edu}
\date{}
\hypersetup{pdftitle={Global existence of difference oper structures
for reductive groups},
  pdfauthor={Rudrendra Kashyap}}

\begin{document}

\begin{abstract}
Let $G$ be a connected reductive complex algebraic
group, $X$ a smooth connected projective complex curve,
and $\tau\in\operatorname{Aut}^0(X)$. We show that every
meromorphic $(G,\tau)$-connection admits a possibly
degenerate $(G,\tau)$-oper structure, and that every
irreducible meromorphic $(G,\tau)$-connection admits
a $(G,\tau)$-oper structure. Both assertions apply to multiplicative and additive difference connections on $\mathbb P^1$ and to difference connections
associated with translations on elliptic curves.
\end{abstract}

\maketitle
\pagestyle{plain}

\section{Introduction}

Throughout this paper, we work over $\mathbb C$. Let $G$ be a connected reductive algebraic group and $X$ a smooth connected projective curve. Put $K=\mathbb C(X)$. Fix opposite Borel subgroups $B_+,B_-\subset G$ with a common maximal torus $T$. Let $N_-$ be the unipotent radical of $B_-$. Denote the Lie algebras of $G$, $B_-$, and $N_-$ by $\mathfrak g$, $\mathfrak b_-$, and $\mathfrak n_-$, respectively.
Set $ \mathfrak g^{(-1)}
    :=\{x\in\mathfrak g:[x,\mathfrak n_-]\subset\mathfrak b_-\}.$

A meromorphic connection on the trivial principal $G$-bundle is
of the form $ \nabla=d+A,\; A\in\mathfrak g\otimes_{\mathbb C}
    \Omega^1_{K/\mathbb C}.$
Arinkin proved that every such connection is gauge equivalent
to a connection of the form $d+A'$, where
$
    A'\in\mathfrak g^{(-1)}\otimes_{\mathbb C}
    \Omega^1_{K/\mathbb C};
$
see \cite[Theorem~A]{Ar}. In other words, every meromorphic
$G$-connection admits a possibly degenerate oper structure.
Moreover, if the connection is irreducible, the resulting oper
is generically nondegenerate \cite[Corollary~1.1]{Ar}.
The local existence of oper structures on the formal
punctured disc was established by Frenkel and Zhu
\cite{FZ}. For $q\in\C^\times$ not a root of unity, the corresponding result for $q$-connections was established in joint work with Singh \cite[Theorem~1.1]{KS}.
The purpose of the present paper is to establish
difference analogues of Arinkin's global existence results.

Let \(W=N_G(T)/T\) be the Weyl group. Choose an ordering \(s_1,\ldots,s_r\) of the simple reflections, put \(c=s_1\cdots s_r\), and fix a representative \(\dot c\in N_G(T)\).

Let \(\Aut(X)\) denote the automorphism group of $X$ and let  \(\Aut^0(X)\) denote the identity component of \(\Aut(X)\). Let $\tau\in\Aut(X)$ and write $\sigma=\tau^*$ for the induced automorphism of $K$.

\begin{definition}
Let $\mathcal F_G$ be a principal $G$-bundle on $X$.
A meromorphic $(G,\tau)$-connection on $\mathcal F_G$ is an
isomorphism of principal $G$-bundles $ A:\mathcal F_G|_U\xrightarrow{\sim}
 (\tau^*\mathcal F_G)|_U$ over some dense open subset $U\subset X$.
\end{definition}

In the case where $X=\mathbb P^1$ and $\tau(z)=qz$ for
$q\in\mathbb C^\times$ not a root of unity, this recovers
the usual notion of a meromorphic $(G,q)$-connection
\cite[Section~2.2]{FKSZ}.

By Tsen's theorem, $K$ has cohomological dimension one.
Since $G$ is connected, Steinberg's theorem implies that
$H^1(K,G)=1$ (see \cite[Chapter~II, \S3.3 and
Chapter~III, \S2.3]{Ser}). Thus $\mathcal F_G$ admits a rational
trivialization. In such a trivialization, the connection is
represented by an element $A\in G(K)$. A change of trivialization
by $g\in G(K)$ replaces $A$ by
\begin{equation}\label{eq:gauge}
    A^g=\sigma(g)Ag^{-1}.
\end{equation}

\begin{definition}
Let $A$ be a meromorphic $(G,\tau)$-connection on $\mathcal F_G$
and $\mathcal F_{B_-}$ a rational reduction of $\mathcal F_G$
to $B_-$. The triple $(\mathcal F_G,A,\mathcal F_{B_-})$ is called
\begin{itemize}
    \item a meromorphic $(G,\tau)$-oper if $ A\in B_-(K)\dot c B_-(K);$
    
    \item a possibly degenerate meromorphic $(G,\tau)$-oper if $ A\in\overline{B_-\dot c B_-}(K),$ where the closure is taken in $G$.
\end{itemize}
Here, $A$ is expressed in a rational trivialization compatible
with $\mathcal F_{B_-}$.
\end{definition}

Both conditions are independent of the choice of compatible
rational trivialization, since any two such trivializations
differ by an element of $B_-(K)$.

The relation between $q$-opers and quantum integrable
systems has been developed in \cite{KSZ,FKSZ}, where
certain twisted $q$-opers with regular singularities
on $\PP^1$ are related to solutions of the Bethe Ansatz
equations. These results are closely related to the
quantum $q$-Langlands correspondence of Aganagic,
Frenkel and Okounkov \cite{AFO}, which relates
$q$-deformed conformal blocks for quantum affine
algebras and deformed $\mathcal W$-algebras.
In the present paper, we consider the existence of
possibly degenerate oper structures on arbitrary
meromorphic difference connections.

Our main result is the following theorem.

\begin{theorem}\label{thm:main}
Suppose $\tau\in\Aut^0(X)$. For any $A\in G(K)$ and any
Coxeter element $c$, there exists $g\in G(K)$ such that $\sigma(g)Ag^{-1}\in\overline{B_-\dot c B_-}(K).$
\end{theorem}

The proof of Theorem~\ref{thm:main} is given in Section~\ref{sec:deform}.

\begin{remark}
While Arinkin works with dg-stacks of connections and
opers \cite[\S2.1]{Ar}, our proof is carried out entirely
in the setting of classical algebraic geometry.
\end{remark}

A meromorphic \((G,\tau)\)-connection is called \emph{irreducible} if it preserves no rational reduction to a proper parabolic subgroup of \(G\). Equivalently, its gauge class does not meet \(P(K)\) for any proper standard parabolic subgroup \(P\).

\begin{corollary}\label{cor:irred}
Under the hypotheses of Theorem~\ref{thm:main}, if $A$ is
irreducible, then there exists $g\in G(K)$ such that $\sigma(g)Ag^{-1}\in B_-(K)\dot c B_-(K).$
\end{corollary}

\begin{proof}
By Theorem~\ref{thm:main}, there exists $g\in G(K)$ such that
$\sigma(g)Ag^{-1}$ belongs to the Bruhat cell corresponding
to some $w\leq c$. If $w<c$, a reduced expression for $w$
is a proper subword of the reduced expression for $c$.
Thus $B_-\dot w B_-$ is contained in a proper standard
parabolic subgroup $P\subsetneq G$. Consequently,
$\sigma(g)Ag^{-1}\in P(K)$, contrary to irreducibility.
\end{proof}

Since $\Aut(\PP^1)=\operatorname{PGL}_2(\C)$ is connected,
Theorem~\ref{thm:main} and Corollary~\ref{cor:irred}
apply to every automorphism of $\PP^1$, including the
multiplicative and additive difference cases. They also
apply to translations on elliptic curves.

\begin{remark}
For $G=\mathrm{GL}_n$ and $\tau$ of infinite order,
the cyclic vector theorem \cite[Theorem~B.2]{HS}
gives an oper structure for the standard ordering
of the simple reflections, even if the connection
is reducible.
\end{remark}

\begin{remark}
Suppose that $G$ is simple and simply connected of type
$A$, $D$, or $E$. Combining Corollary~\ref{cor:irred}
with Zeitlin's Steinberg reduction
\cite[Theorem~5.21]{Z}, we obtain that every irreducible
meromorphic $(G,\tau)$-connection with $\tau\in\Aut^0(X)$
is gauge equivalent to one of the form
\[
    u t\dot c,\qquad
    u\in (N_-\cap\dot c N_+\dot c^{-1})(K),
    \quad t\in T(K),
\]
where $N_+$ is the unipotent radical of $B_+$.
\end{remark}

\begingroup
\renewcommand{\addcontentsline}[3]{}
\section*{Acknowledgments}
\endgroup

I thank Rahul Singh for introducing me to the theory
of $q$-opers. I am partially supported by NSF grant
DMS-2402553.

\section{Rational Borel reductions and relative position}\label{sec:flags}

Put $B=B_-$ and let $F=G/B$ be the flag variety of $G$.
Fix a rational trivialization of $\mathcal F_G$.
With respect to this trivialization, a rational $B$-reduction
of $\mathcal F_G$ corresponds to a point $s\in F(K)$, or,
equivalently, to a rational map $s:X\dashrightarrow F$.
Since $X$ is a smooth curve and $F$ is proper, every such
rational map extends uniquely to a morphism $s:X\to F$.
We write $\tau^*s=s\circ\tau$.

Similarly, a rational reduction of $\mathcal F_G$ to a
parabolic subgroup $P\subset G$ corresponds to a point
$p\in(G/P)(K)$, which we also regard as a morphism
$p:X\to G/P$. By the Bruhat decomposition, the natural maps
$G(K)\to F(K)$ and $G(K)\to (G/P)(K)$ are surjective.

A rational $P$-reduction corresponding to $p$ is preserved
by the connection $A$ if $ Ap=\tau^*p$ in $(G/P)(K)$.

For $xB,yB\in F(K)$, their \emph{relative position}
$\pos(xB,yB)$ is the unique element $w\in W$ such that $x^{-1}y\in B(K)\dot w B(K).$

Let $s=kB\in F(K)$, where $k\in G(K)$.
The gauge transformation by $k^{-1}$ gives a rational
trivialization compatible with the reduction $s$, in which
the connection is represented by $\sigma(k)^{-1}Ak$.

Since $\tau^*s=\sigma(k)B$ and $As=AkB$, the reduction $s$
defines a $(G,\tau)$-oper structure if and only if $\pos(\tau^*s,As)=c.$ By the Bruhat closure relation, it defines a possibly degenerate $(G,\tau)$-oper structure if and only if $\pos(\tau^*s,As)\leq c,$ where $\leq$ denotes the Bruhat order.

For $w\in W$, put
\[
    O_w=\{(xB,yB)\in F\times F:
    x^{-1}y\in B\dot wB\}.
\]
Let $Z_c=\overline{O_c}$, equipped with the reduced scheme
structure. By the Bruhat closure relation,
\[
    Z_c=\bigcup_{w\leq c}O_w
    =\{(x,y)\in F\times F:\pos(x,y)\leq c\}.
\]

Consequently, a rational Borel reduction $s\in F(K)$ defines
a $(G,\tau)$-oper structure if and only if $ (\tau^*s,As)\in O_c(K),$ and a possibly degenerate $(G,\tau)$-oper structure if and only if $(\tau^*s,As)\in Z_c(K).$

Let $P_i$ be the minimal parabolic subgroup containing $B$
corresponding to the simple reflection $s_i$, and let
$\pi_i:F\to G/P_i$ be the natural projection.

\begin{definition}
A \emph{gallery of type $(s_1,\ldots,s_r)$} is a sequence
of flags $(x_0,\ldots,x_r)\in F^{r+1}$ such that
\[
    \pi_i(x_{i-1})=\pi_i(x_i),
    \qquad i=1,\ldots,r.
\]
Equivalently, $\pos(x_{i-1},x_i)\in\{1,s_i\}$.
We allow stationary steps, i.e., two consecutive
flags $x_{i-1}$ and $x_i$ may coincide.
The flags $x_0$ and $x_r$ are called the endpoints
of the gallery.
\end{definition}

The variety of galleries of type $(s_1,\ldots,s_r)$ is
\[
    \Gamma_c=
    \{(x_0,\ldots,x_r)\in F^{r+1}:
    \pi_i(x_{i-1})=\pi_i(x_i),\ 1\leq i\leq r\}.
\]
Equivalently, $\Gamma_c$ is the iterated fiber product
\[
    \Gamma_c=
    F\times_{G/P_1}F\times_{G/P_2}
    \cdots\times_{G/P_r}F.
\]
This is the relative version of the Bott--Samelson
variety described in \cite[\S1.1]{Mag}.
The projection
$
    e:\Gamma_c\longrightarrow F\times F,\;
    (x_0,\ldots,x_r)\longmapsto(x_0,x_r)
$ is called the endpoint map.

\begin{lemma}\label{lem:gallery}
The variety $Z_c$ is smooth of dimension $\dim F+r$, where $r$ is the semisimple rank of $G$. In particular, its codimension in $F\times F$ is $\dim F-r$.
\end{lemma}
\begin{proof}
Since $P_i/B\simeq\PP^1$, the variety $\Gamma_c$ is an
iterated $\PP^1$-bundle over $F$. In particular, it is
smooth of dimension $\dim F+r$. By the Bruhat multiplication
rule, the image of the endpoint map $e$ is $Z_c$.

We claim that $e:\Gamma_c\to Z_c$ is an isomorphism.
For each $i$, let $Q_i$ be the maximal standard parabolic
subgroup corresponding to the set of simple reflections
$\{s_1,\ldots,s_r\}\setminus\{s_i\}$, and let
$\rho_i:F\to G/Q_i$ be the natural projection.
Recall that the morphism
\[
    F\longrightarrow\prod_{i=1}^r G/Q_i,\qquad
    x\longmapsto(\rho_1(x),\ldots,\rho_r(x))
\]
is a closed immersion.

Since $P_i\subset Q_k$ for $k\ne i$, the $i$-th step
of a gallery can change only the component in $G/Q_i$.
As each simple reflection occurs exactly once, the
intermediate flags are determined by the endpoints
$x_0$ and $x_r$. More precisely,
\[
    \rho_k(x_j)=
    \begin{cases}
        \rho_k(x_r), & k\leq j,\\
        \rho_k(x_0), & k>j.
    \end{cases}
\]
These formulas define morphisms from $Z_c$ to
$\prod_{k=1}^r G/Q_k$. Since $Z_c$ is reduced and their
images lie in $F$ at every geometric point, they factor
through $F$ and define an inverse to the endpoint map.

Thus $Z_c\simeq\Gamma_c$, and the assertion follows.
\end{proof}

\begin{remark}
The gallery description relates $Z_c$ to the subspace
$\mathfrak g^{(-1)}$ defining possibly degenerate
differential opers in \cite[\S1.1]{Ar}.
Indeed, at the constant gallery $(B,\ldots,B)$,
the successive tangent vectors differ by elements of
$\Lie(P_i)/\mathfrak b_-$, whose direct sum is
$\mathfrak g^{(-1)}/\mathfrak b_-$. Thus
\[
    T_{(B,B)}Z_c
    =
    \left\{(u,v)\in(\mathfrak g/\mathfrak b_-)^2:
    v-u\in\mathfrak g^{(-1)}/\mathfrak b_-\right\}.
\]
Consequently, the difference map $(u,v)\mapsto v-u$
induces an isomorphism
\[
    N_{Z_c/F^2,(B,B)}
    \simeq \mathfrak g/\mathfrak g^{(-1)}.
\]
\end{remark}

\begin{lemma}\label{lem:parabolic}
Let $s\in F(K)$ and suppose that
$w=\pos(\tau^*s,As)<c$.
Let $J$ be the set of simple reflections occurring in a
reduced expression for $w$, and let $P_J$ be the
corresponding standard parabolic subgroup.
Then $P_J\subsetneq G$, and the rational $P_J$-reduction
induced by $s$ is preserved by $A$.
\end{lemma}

\begin{proof}
By the subword criterion for the Bruhat order, $J$ is
a proper subset of $\{s_1,\ldots,s_r\}$, so $P_J\subsetneq G$.
Write $s=kB$ for some $k\in G(K)$. Since
$\pos(\tau^*s,As)=w$, we have
\[
    \sigma(k)^{-1}Ak\in B(K)\dot wB(K)\subset P_J(K).
\]
Consequently,
$
    AkP_J=\sigma(k)P_J=\tau^*(kP_J),
$
which means that $A$ preserves the rational
$P_J$-reduction corresponding to $kP_J$.
\end{proof}

We may reduce the proof of Theorem~\ref{thm:main} to
the case of a semisimple group of adjoint type.
Indeed, put $H=G_{\rm ad}$ and let $\overline A\in H(K)$
be the image of $A\in G(K)$. The natural projection
$G\to H$ identifies their flag varieties and preserves
relative positions. Thus a rational flag satisfying
the closed Coxeter condition for $\overline A$ also
satisfies it for $A$. By the Bruhat decomposition,
such a flag has a representative in $G(K)$.

If $H$ is trivial, the theorem is immediate.
Henceforth, we assume that $H$ has positive rank.

\section{Coxeter flags for ordinary conjugation}\label{sec:ordinary}

Let $B_H$ be the image of $B$ under the canonical
projection $G\to H$. We identify $F=G/B$ with $H/B_H$
and put $r=\operatorname{rank}H$.
The standard parabolic subgroups of $H$ are the images
of those of $G$ under this projection. An element $b\in H$ is called regular if $\dim Z_H(b)=r$, where $Z_H(b)=\{h\in H:hb=bh\}.$
For $b\in H$, put \[Y(b):=\{x\in F:\pos(x,bx)\leq c\}.\]
We equip $Y(b)$ with the scheme structure given by
the inverse image of $Z_c$ under the morphism
\[
    F\longrightarrow F\times F,\qquad
    x\longmapsto(x,bx).
\]
We first establish the following properties of $Y(b)$.

\begin{lemma}\label{lem:ordinary}
\leavevmode
\begin{enumerate}[label=\textup{(\arabic*)}]

\item If $b\in H$ is regular semisimple, the graph of
$x\mapsto bx$ is transverse to $Z_c$ at every point
$(x,bx)$ with $x\in Y(b)$. In particular, $Y(b)$ is
smooth of pure dimension $r$.

\item If $b\in H$ is regular semisimple, then
$Y(b)$ contains an open dense orbit of dimension $r$
under the action of the maximal torus
$T_b=Z_H(b)^\circ$.

\item If $b\in H$ is regular, there exists a flag
$x\in F$ such that $\pos(x,bx)=c$ and the graph of
$x\mapsto bx$ is transverse to $Z_c$ at $(x,bx)$.

\end{enumerate}
\end{lemma}
\begin{proof}
\textup{(1)}
By the Killing form, the cotangent space $T_x^*F$ is
identified with the nilpotent radical of the Borel Lie
algebra corresponding to $x$.
Suppose that a covector
$
    (\xi,\eta)\in T_x^*F\oplus T_{bx}^*F
$
annihilates the tangent spaces to both the diagonal
$H$-orbit through $(x,bx)$ and the graph of $x\mapsto bx$.
Then
\[
    \xi+\eta=0,\qquad
    \xi+\Ad(b^{-1})\eta=0.
\]
It follows that $\Ad(b)\xi=\xi$.
Since $b$ is regular semisimple, we have
$\xi\in\Lie T_b$. But $\xi$ is nilpotent, and hence
$\xi=\eta=0$.

Thus the graph is transverse to every diagonal $H$-orbit
that it meets, and consequently to $Z_c$.
By Lemma~\ref{lem:gallery}, $Y(b)$ is smooth of pure
dimension $r$. Moreover, for each $w<c$, the locus
\[
    \{x\in Y(b):\pos(x,bx)=w\}
\]
has dimension at most $\ell(w)<r$.

\medskip
\noindent
\textup{(2)}
The assertion is the Coxeter case of
\cite[Proposition~2.9]{KSS}. We give a direct proof.

Since $T_b$ commutes with $b$, it acts on $Y(b)$.
As $Y(b)$ is projective, each connected component
contains a $T_b$-fixed point by the Borel fixed point
theorem.

Every $T_b$-fixed flag belongs to $Y(b)$, since
$b\in T_b$. Two fixed flags related by a simple
reflection $s_i$ lie on a $T_b$-stable projective line
in a fiber of $\pi_i:F\to G/P_i$.
For every flag $x$ on this line,
\[
    \pos(x,bx)\leq s_i\leq c.
\]
Hence these lines connect all the $T_b$-fixed flags
inside $Y(b)$. It follows that $Y(b)$ is connected,
and therefore irreducible by smoothness.

At a $T_b$-fixed flag $x$, the weights of $T_b$ on the
tangent lines to these $r$ curves are the negative
simple roots relative to the Borel subgroup corresponding
to $x$. Since the simple roots are linearly independent,
the action of $T_b$ on $Y(b)$ has finite kernel and
hence finite generic stabilizer. Since
$\dim T_b=\dim Y(b)=r$, a generic $T_b$-orbit is open
and dense in $Y(b)$.

\medskip
\noindent
\textup{(3)}
Let $\widetilde H\to H$ be the simply connected
semisimple cover, let $\widetilde B$ be the inverse
image of $B_H$, and choose a lift $\widetilde b$
of $b$. Since the covering is central and \'{e}tale,
$\widetilde b$ is regular. Here $\dot c$ denotes a representative of $c$ in $\widetilde H$.

By Steinberg's theorem
\cite[Theorems~1.4--1.5, \S\S7--8]{St},
the conjugacy class of $\widetilde b$ meets the
Steinberg section contained in
$\widetilde B\dot c\widetilde B$.
The differential of the adjoint quotient identifies
the tangent space to the Steinberg section with
the tangent space to the quotient, while its kernel
is the tangent space to the regular conjugacy class.
Hence the conjugacy class is transverse to
$\widetilde B\dot c\widetilde B$ at the point of
intersection.

Consider the smooth morphisms
\[
    \widetilde H\times\widetilde H\longrightarrow F\times F,
    \qquad (k_1,k_2)\longmapsto
    (k_1\widetilde B,k_2\widetilde B),
\]
and
\[
    \widetilde H\times\widetilde H\longrightarrow\widetilde H,
    \qquad (k_1,k_2)\longmapsto k_1^{-1}k_2.
\]
Under these morphisms, the inverse images of $O_c$
and $\widetilde B\dot c\widetilde B$ coincide.
The pair $(k,\widetilde b k)$ maps to $(x,bx)$ under
the first morphism, where $x=k\widetilde B$, and to
$k^{-1}\widetilde b k$ under the second morphism.

Since the differential of the conjugation map
$k\mapsto k^{-1}\widetilde b k$ surjects onto the
tangent space to the conjugacy class, the transversality
of this class to $\widetilde B\dot c\widetilde B$
implies the transversality of the graph of $x\mapsto bx$
to $O_c$ at the corresponding point $(x,bx)$.
Since $O_c$ is open in $Z_c$, the assertion follows.
\end{proof}

Suppose now that $b\in H(K)$ is regular semisimple.
By Lemma~\ref{lem:ordinary}, $Y(b)_{\overline K}$ contains
a unique open $T_b$-orbit, which therefore descends to
an open subvariety $O_b\subset Y(b)$ defined over $K$.
The dimension estimate in the same lemma implies that
$\pos(x,bx)=c$ for every geometric point $x$ of $O_b$.
Since $T_b$ is commutative, the stabilizers of all
geometric points of $O_b$ coincide and define a finite
subgroup $S_b\subset T_b$ over $K$. Thus $O_b$ is a
torsor under the torus $T_b/S_b$.

The following lemma is a special case of \cite[Theorems~1.3(b) and~2.3]{CTG}. We include a direct proof.

\begin{lemma}\label{lem:approx}
Let $S$ be a torus over $K=\C(X)$ and let $P$ be an
$S$-torsor. Then $P(K)\ne\varnothing$. Moreover, for
any finite subset $D\subset X(\C)$, the diagonal map
\[
    P(K)\longrightarrow\prod_{p\in D}P(K_p)
\]
has dense image with respect to the product of the
$p$-adic topologies, where $K_p$ denotes the completion
of $K$ at $p$.
\end{lemma}

\begin{proof}
Both $K$ and $K_p\simeq\C((t))$ have cohomological
dimension one. By Steinberg's theorem
\cite[Chapter~III, \S2.3]{Ser}, every torsor under
a torus over either field is trivial. In particular,
$P(K)\ne\varnothing$, and choosing a $K$-point of $P$
identifies $P$ with $S$.

Let $L/K$ be a finite splitting field of $S$. The norm
morphism
\[
    N:\operatorname{Res}_{L/K}(S_L)\longrightarrow S
\]
is surjective and has a torus as its kernel.
By the preceding vanishing result, the induced maps
on $K_p$-points are surjective.

Since $S_L$ is split, the density of $L$ in the
product of its completions at the places lying above
$D$ implies that the diagonal map
\[
    S_L(L)\longrightarrow
    \prod_{p\in D}\prod_{v\mid p}S_L(L_v)
\]
has dense image. The assertion follows from the
continuity and surjectivity of the local norm maps.
\end{proof}

Fix $a\in H(K)$ and choose a finite subset
$D\subset X(\C)$ such that $a:X\setminus D\to H$
is a morphism. Let $U\subset X\times F$ be the domain
of definition of the rational map
\[
    m:X\times F\dashrightarrow F,\qquad
    (z,x)\longmapsto a(z)x.
\]
Since $X\times F$ is smooth and $F$ is proper, the
valuative criterion of properness implies that $m$
is defined at every codimension-one point of $X\times F$.
In particular, for every $p\in X(\C)$, the fiber
$U_p$ is a nonempty open subset of $F$.
Denote the restriction of $m$ to $U_p$ by $m_p:U_p\to F$.

For $h\in H(\C)$, consider the closed subscheme
\[
    Y_h=\{(z,x)\in U:(x,hm(z,x))\in Z_c\},
\]
with the induced inverse-image scheme structure.
We call a point $(p,x)\in Y_h$ transverse if the graph
of $hm_p$ is transverse to $Z_c$ at $(x,hm_p(x))$.
By the relative Jacobian criterion, the projection
$Y_h\to X$ is smooth of relative dimension $r$
at every transverse point.

\begin{proposition}\label{prop:translate}
There exist $h\in H(\C)$ and a finite subset
$D'\supset D$ of $X(\C)$ such that $ha(z)$ is regular
on $X\setminus D$ and regular semisimple on
$X\setminus D'$. Moreover, for every $p\in D'$,
the fiber of $Y_h\to X$ over $p$ contains a
transverse point.
\end{proposition}

\begin{proof}
Fix $p\in D$ and choose $x\in U_p$.
By transitivity of the $H$-action on $F$, there exists
$h_0\in H$ such that $h_0m_p(x)=x$.
Choose a cocharacter
$\lambda:\Gm\to\operatorname{Stab}_H(x)$ whose weights
on $T_xF$ are positive, and put $h_t=\lambda(t)h_0$.
Then $h_tm_p(x)=x$ and $\lim_{t\to 0}d(h_tm_p)_x=0.$

Hence $1-d(h_tm_p)_x$ is invertible for some $t\ne 0$,
so the graph of $h_tm_p$ is transverse to the diagonal
at $(x,x)$, and therefore to $Z_c$.

By the same invertibility condition, the projection
\[
    \{(h,y)\in H\times U_p:hm_p(y)=y\}
    \longrightarrow H
\]
is \'{e}tale at $(h_t,x)$. Since \'{e}tale morphisms are open,
there is a nonempty open subset of $H$ consisting of
elements $h$ for which the fiber of $Y_h$ over $p$
contains a transverse fixed point.

By \cite[Theorem~1.3]{St}, the nonregular locus in $H$
has codimension at least three. Since
$(h,z)\mapsto(ha(z),z)$ is an automorphism of
$H\times(X\setminus D)$, the locus
\[
    \{(h,z)\in H\times(X\setminus D):
      ha(z)\text{ is not regular}\}
\]
has dimension at most $\dim H-2$.
Its projection to $H$ is therefore not dense.
Thus, for $h$ in a nonempty open subset of $H$,
the element $ha(z)$ is regular for every $z\notin D$.

Fix $z_0\notin D$ and impose the additional open
condition that $ha(z_0)$ be regular semisimple.
Since $H$ is irreducible, this condition and the
finitely many open conditions above can be satisfied
simultaneously. For such an $h$, let $D'$ be the union
of $D$ and the finite set of points outside $D$
where $ha(z)$ is not regular semisimple.
At each $p\in D'\setminus D$, the existence of a
transverse point follows from
Lemma~\ref{lem:ordinary}(3).
\end{proof}

\section{An unobstructed rational flag}\label{sec:unobstructed}

Fix $h$ and $D'$ as in Proposition~\ref{prop:translate}
and put $b=ha\in H(K)$. Let $s:X\to F$ be a morphism
whose graph is contained in $Y_h$, and define
\[
    j_s:X\longrightarrow Z_c,\qquad
    z\longmapsto(s(z),hm(z,s(z))).
\]
Suppose that $(z,s(z))$ is transverse for every $z\in X$.
By transversality, we have an exact sequence of vector
bundles on $X$
\begin{equation}\label{eq:normal}
    0\longrightarrow E_s\longrightarrow s^*T_F
    \xrightarrow{\delta_s}j_s^*N_{Z_c/F^2}
    \longrightarrow 0,
\end{equation}
where $\delta_s$ sends $v$ to the class of
$(v,d_x(hm)v)$ in the normal bundle.
The bundle $E_s$ is the restriction of the relative
tangent bundle of $Y_h\to X$ to the section
$z\mapsto(z,s(z))$. By Lemma~\ref{lem:gallery},
it has rank $r$.

\begin{proposition}\label{prop:goodsection}
There is a section \(s\) of \(Y_h\to X\) which is everywhere transverse and
satisfies \(H^1(X,E_s)=0\).
\end{proposition}
\begin{proof}
Let $\mathcal T$ be the saturated subbundle of
$\Lie H\otimes\cO_X$ whose generic fiber is $\Lie T_b$.
On $X\setminus D'$, it coincides with the kernel of
$\Ad(b)-1$. Let $D_0$ be a general member of a sufficiently ample linear system. Then $D_0$ is reduced, disjoint from
$D'$, and by Serre vanishing satisfies
$H^1(X,\mathcal T(D_0))=0$.
For each $p\in D_0$, choose a flag $x_p$ fixed by the
maximal torus $Z_H(b(p))^\circ$. Since $b(p)$ belongs
to this torus, we have $b(p)x_p=x_p$, and hence
$(p,x_p)$ is a transverse point of $Y_h$ by
Lemma~\ref{lem:ordinary}(1).
For each $p\in D'$, choose a transverse point
$(p,x_p)\in Y_h$ as in Proposition~\ref{prop:translate}.

We claim that there exists a flag in $O_b(K)$ whose
reduction at each of these points is $x_p$.
Since $Y_h\to X$ is smooth at $(p,x_p)$, the point
$x_p$ lifts to a section over $\widehat{\cO}_{X,p}$,
giving a point of $Y(b)(K_p)$.
Moreover, $O_b(K_p)$ is dense in $Y(b)(K_p)$ for the
$p$-adic topology. Indeed, by Hensel's lemma, an \'{e}tale
chart identifies a sufficiently small neighborhood
of any $K_p$-point with an open subset of $K_p^r$.
The image of the complement of $O_b$ under this chart
is contained in a proper closed subset of $\mathbb A^r$,
which has empty interior in the $p$-adic topology.
Since the reduction map is locally constant, we may
therefore choose a point of $O_b(K_p)$ reducing to $x_p$.
Applying Lemma~\ref{lem:approx} to the torus torsor $O_b$
proves the claim.

By properness of $F$, the resulting rational flag
extends uniquely to a morphism $s:X\to F$.
Its graph is contained in $U$ by the choice of its
reductions at $D$. Since $Y_h$ is closed in $U$ and
contains the generic point of the graph, it contains
the entire graph. The resulting section is transverse
at every point of $D'$ by construction, and elsewhere
by Lemma~\ref{lem:ordinary}(1).

It remains to prove that $H^1(X,E_s)=0$.
The infinitesimal action of $H$ on $F$ induces a
morphism $\mathcal T\to s^*T_F$. Since $T_b$ preserves
$Y(b)$, this morphism factors generically, and hence
everywhere, through $E_s$.
At each point of $D_0$, the induced map on fibers
vanishes because $s(p)=x_p$ is fixed by the
centralizer torus. Thus the morphism factors through
$E_s(-D_0)$, giving
\[
    \mathcal T(D_0)\longrightarrow E_s.
\]
Since $s$ belongs generically to the open orbit $O_b$,
this morphism is generically an isomorphism.
It is therefore injective with torsion cokernel.
The vanishing of $H^1(X,\mathcal T(D_0))$ now implies
$H^1(X,E_s)=0$.
\end{proof}

\begin{remark}
The vanishing argument parallels \cite[\S6.2]{Ar}.
In both proofs, the kernel of the deformation operator
contains a locally free subsheaf with torsion quotient
and vanishing first cohomology.
Arinkin obtains this subsheaf by modifying a torus
bundle. Here it is the image of
$\mathcal T(D_0)\hookrightarrow E_s$, obtained by
prescribing torus-fixed flags along $D_0$.
\end{remark}

\section{Deformation and specialization}\label{sec:deform}

Fix an $H$-equivariant embedding $F\hookrightarrow\PP(V)$,
where $V$ is a finite-dimensional representation of $H$.
For a morphism $s:X\to F$, put $\deg s=\deg s^*\cO_{\PP(V)}(1).$

Let $S$ be an irreducible complex variety and
$\tau:S\times X\to X$ a family of automorphisms of $X$.
For $u\in S(\C)$, write $\tau_u(z)=\tau(u,z)$.
Assume that $\tau_e=\mathrm{id}_X$ for some $e\in S(\C)$.
In the proof of Theorem~\ref{thm:main}, we take
$S=\Aut^0(X)$ with its natural action on $X$.

\begin{proposition}\label{prop:smooth}
Let $s:X\to F$ be the morphism constructed in
Proposition~\ref{prop:goodsection}.
Consider the scheme of triples $(h',u,s')$, where
$h'\in H$, $u\in S$, and $s':X\to F$ is a morphism
satisfying the following conditions:
\begin{enumerate}
    \item $\deg s'=\deg s$;
    \item the graph of $s'$ is contained in the domain
of definition $U$ of $m$;
    \item the morphism
    \begin{equation}\label{eq:coupled}
        z\longmapsto
        \big(s'(\tau_u(z)),h'm(z,s'(z))\big)
    \end{equation}
    factors through $Z_c$.
\end{enumerate}
The natural projection $(h',u,s')\mapsto(h',u)$
to $H\times S$ is smooth at $(h,e,s)$.
\end{proposition}
\begin{proof}
The scheme of morphisms $X\to F$ of fixed degree is
of finite type. The condition that the graph be
contained in $U$ is open by properness of $X$.
On this open subscheme, the factorization through $Z_c$
is a closed condition, obtained by pulling back the
closed immersion
\[
    \Hom(X,Z_c)\hookrightarrow\Hom(X,F^2)
\]
along the morphism induced by \eqref{eq:coupled}.
Thus the projection to $H\times S$ is of finite presentation.

Consider a small extension $R'\twoheadrightarrow R$
of local Artinian $\C$-algebras with residue field $\C$
and kernel $I$. Given a triple over $R$ specializing
to $(h,e,s)$ and a lift of $(h',u)$ to $R'$, we seek
a lift of $s'$ to $R'$ for which the morphism \eqref{eq:coupled} factors through $Z_c$.

By smoothness of $F$, such lifts of $s'$ exist locally
on an affine open cover of $X$, without imposing the
incidence condition. Since $\tau_e=\mathrm{id}_X$,
the lifted automorphism preserves these open subsets.
For each local lift, the obstruction to factorization
through $Z_c$ is a section of
$j_s^*N_{Z_c/F^2}\otimes I$.
Modifying the lift by a section
$v$ of $s^*T_F\otimes I$ changes this obstruction by
$\delta_s(v)$, since $\tau_e=\mathrm{id}_X$ and
$I$ is annihilated by the maximal ideal of $R'$.
By the surjectivity of $\delta_s$ in \eqref{eq:normal},
the obstruction can be eliminated locally.

The differences between the resulting local lifts
form a \v{C}ech cocycle with values in $E_s\otimes I$.
Since $H^1(X,E_s)=0$ by Proposition~\ref{prop:goodsection},
this cocycle is a coboundary. Hence the local lifts
can be modified to agree on overlaps, giving the
required global lift.

The assertion follows from the infinitesimal criterion
for smoothness \cite[Tag 02HX]{Stacks}.
\end{proof}

\begin{remark}
The deformation calculation at $(h,e,s)$ can be
expressed in terms of the complex
\[
    R\Gamma\left(
        X,\left[
        s^*T_F\xrightarrow{\delta_s}
        j_s^*N_{Z_c/F^2}
        \right]\right),
\]
where the two vector bundles are placed in degrees
$0$ and $1$. By \eqref{eq:normal}, this complex is
quasi-isomorphic to $R\Gamma(X,E_s)$, whose cohomology
is concentrated in degree zero by
Proposition~\ref{prop:goodsection}.
This parallels \cite[Proposition~3.3]{Ar}, which
constructs a Higgs oper at which the relative tangent
complex has cohomology only in degree zero.
\end{remark}

\begin{proposition}\label{prop:bounded}
Fix a line bundle $M$ on $X$. The set of parameters
$(h',u)\in H(\C)\times S(\C)$ for which there exists
a rational flag $s'$ represented by a nonzero section
of $M\otimes V$ and satisfying
\[
    \pos(\tau_u^*s',h'as')\leq c
\]
is Zariski closed. Moreover, for each $d$, one can
choose $M$ so that every flag of degree $d$ admits
such a representation.
\end{proposition}

\begin{proof}
Put $P=\PP(H^0(X,M)\otimes V)$.
For each $z\in X(\C)\setminus D$, impose the homogeneous
equations defining $F\subset\PP(V)$ on $v(z)$ and the
bihomogeneous equations defining $Z_c\subset\PP(V)^2$
on the pair
\[
    \big(v(\tau_u(z)),h'a(z)v(z)\big).
\]
These are closed conditions on $P\times H\times S$,
since the evaluations vary algebraically and the
vanishing of the equations is independent of the
local trivializations of $M$. In particular, common
zeros of the homogeneous coordinates are allowed.

The intersection of these closed loci has closed image
in $H\times S$ by projectivity of $P$. Since a nonzero
section $v$ is generically nonzero, the equations above
are equivalent to the condition that $v$ represents
a rational flag $s'$ satisfying
$\pos(\tau_u^*s',h'as')\leq c$.
This proves the first assertion.

For the second assertion, let $s':X\to F$ be a flag
of degree $d$ and put $L=(s')^*\cO_{\PP(V)}(1)$.
Then $s'$ is represented by a section of $L\otimes V$.
If $\deg M\geq d+g(X)$, Riemann--Roch gives
\[
    H^0(X,M\otimes L^{-1})\ne 0.
\]
Multiplication by a nonzero section of $M\otimes L^{-1}$
represents the same rational flag by a section of
$M\otimes V$.
\end{proof}

\begin{remark}
Arinkin uses Drinfeld's compactification to prove that
the image of the forgetful morphism from possibly
degenerate opers to connections is closed under
specialization \cite[Proposition~3.1 and \S4]{Ar}.
Here the projective space
$\PP(H^0(X,M)\otimes V)$ serves a similar purpose:
allowing common zeros of the homogeneous coordinates
gives a closed incidence image for each fixed $M$.
Removing the common zero divisor of a limiting tuple
recovers a rational flag.
\end{remark}

\begin{theorem}\label{thm:curve}
Fix $a\in H(K)$ and a Coxeter element $c$.
There exists an integer $N$ such that, for every
$h'\in H(\C)$ and $u\in S(\C)$, there is a rational
flag $s'$ of degree at most $N$ satisfying
\[
    \pos(\tau_u^*s',h'as')\leq c.
\]
Moreover, if $h'a$ preserves no rational reduction
to a proper parabolic subgroup for $\tau_u$, then
$\pos(\tau_u^*s',h'as')=c$.
\end{theorem}

\begin{proof}
Let $s$ be the flag constructed in
Proposition~\ref{prop:goodsection} and put $d=\deg s$.
By Proposition~\ref{prop:smooth}, the image of the
incidence scheme with flags of degree $d$ contains
a nonempty open subset of $H\times S$.

Choose a line bundle $M$ as in
Proposition~\ref{prop:bounded} so that every flag of
degree $d$ is represented by a nonzero section of
$M\otimes V$. By the same proposition, the corresponding
set of parameters is closed in $H\times S$.
Since it contains a nonempty open subset and
$H\times S$ is irreducible, it coincides with
$H\times S$.

Removing the common zero divisor of the homogeneous
coordinates gives a flag of degree at most $\deg M$.
Thus we may take $N=\deg M$.
The last assertion follows from
Lemma~\ref{lem:parabolic}.
\end{proof}

\begin{proof}[Proof of Theorem~\ref{thm:main}]
If $G$ is a torus, the assertion is immediate.
Otherwise, take $S=\Aut^0(X)$ with its natural action
on $X$. Since $\Aut^0(X)$ is irreducible,
Theorem~\ref{thm:curve}, applied to the image of $A$
in $H(K)$ with $h'=1$, gives a rational flag $s$
satisfying
\[
    \pos(\tau^*s,As)\leq c.
\]
Under the identification $F\simeq G/B$, write
$s=kB$ for some $k\in G(K)$. It follows that
\[
    \sigma(k)^{-1}Ak\in\overline{B\dot cB}(K).
\]
Taking $g=k^{-1}$ completes the proof.
\end{proof}

\end{document}